\documentclass[12pt,a4paper, twoside]{article}

\usepackage{amsmath,amssymb,amsthm,amsfonts,mathrsfs,amscd,environ}
\usepackage{dsfont}
\usepackage{latexsym,enumerate,geometry,extarrows}
\usepackage{stmaryrd}

\usepackage{verbatim,fancyhdr,enumitem}
 \NewEnviron{ews}{%
\begin{equation}\begin{split}
  \BODY
\end{split}\end{equation}
}

\NewEnviron{ews*}{%
\begin{equation*}\begin{split}
  \BODY
\end{split}\end{equation*}
}

 \newtheorem{thm}{Theorem}[section]
 \newtheorem{lem}[thm]{Lemma}

 \newtheorem{defn}{Definition}[section]
 \newtheorem{rem}{Remark}[section]
 
 \numberwithin{equation}{section}

\def\dif{{\mathord{{\rm d}}}}
\def\no{\nonumber}

\def\mR{{\mathbb R}}
\def\mE{{\mathbb E}}

\def\mN{{\mathbb N}}

\def\mE{{\mathbb E}}
\def\mF{{\mathbb F}}

\def\mN{{\mathbb N}}

\def\mR{{\mathbb R}}

\def\sF{{\mathscr F}}

\def\sC{{\mathscr C}}

\def\sF{{\mathscr F}}

\def\sL{{\mathscr L}}

\def\sP{{\mathscr P}}

\def\bd{\begin{defn}}
\def\ed{\end{defn}}
\def\bl{\begin{lem}}
\def\el{\end{lem}}
\def\bt{\begin{thm}}
\def\et{\end{thm}}
\def\br{\begin{rem}}
\def\er{\end{rem}}

\allowdisplaybreaks

\title{{\bf Distribution-flow dependent  BSDEs }
}
\author{
{\bf Hao Wu$^{a)}$}\\
\footnotesize{$^{a)}$School of Mathematics and Statistics,
South-Central Minzu University}\\
\footnotesize{ Wuhan, Hubei 430000, P.R.China}\\
\footnotesize{Email: wuhaomoonsky@163.com}
}

\begin{document}

\maketitle

\begin{abstract}
In this article,
we introduce a novel class of backward stochastic differential equations, called  distribution-flow dependent  backward stochastic differential equations(DFDBSDEs), which  depend on the entire
distribution flow. We get the existence and uniqueness of solution. Furthermore,  we investigate  the comparison theorem.  By using the comparison theorem,  we get the minimal solution for this type equation under the continuous conditions.
\end{abstract}\noindent

\noindent


\section{Introduction}
Throughout this paper,   let     $(\Omega, \sF, \mF:=\{\sF_{t}\}_{t\geq 0}, P)$ be  a complete probability space and $\{B_t, t\in [0,T]\}$ be a standard  $m$-Brownian motion defined on  this  probability space. For $p\geq 1, $ denote $L^{p}_{\sF_{T}}(\Omega; \mR^{d}):= \{\mR^{d}$-valued $\sF_{T}-$ measurable random variables such that  $\|\xi\|_{L^{p}_{\sF_{T}}}:=(\mE[|\xi|^{p}])^{\frac{1}{p}}<  \infty \}.$ Let $\sP_{p} := \mathcal{P}_{p}(\mathbb{R}^d)$ denote the space
of all probability measures with finite $p-$th moment on $\mathbb{R}^d$. Define
$C_{\sP_{2}} $
as the space of  mappings $\mu^{\cdot}$ from $\eta \in L^{2}_{\sF_{T}}(\Omega; \mR^{d})$
into $\mu^{\eta}\in \mathcal{P}_{2}(\mathbb{R}^d)$ satisfying $\|\mu^{\eta}\|_{C_{\sP_{2}}}
:= \sup_{\eta \in L^{2}_{\sF_{T}}(\Omega; \mR^{d})}
\frac{W_2(\mu^\eta, \delta_{0})}{(1+\|\eta\|^{2}_{L^{2}_{\sF_{T}}})^{\frac{1}{2}}}<\infty. $   Denote
$C_{\sP_{1}} $
by the space of  mappings $\mu^{\cdot}$ from $\eta \in L^{1}_{\sF_{T}}(\Omega; \mR^{d})$
into $\mu^{\eta}\in \mathcal{P}_{1}(\mathbb{R}^d)$ satisfying $\|\mu^{\eta}\|_{C_{\sP_{1}}}
:= \sup_{\eta \in L^{2}_{\sF_{T}}(\Omega; \mR^{d})}
\frac{W_1(\mu^\eta, \delta_{0})}{(1+\|\eta\|_{L^{2}_{\sF_{T}}})^{\frac{1}{2}}}<\infty. $
In the past, the research  on  backward stochastic differential equations (BSDEs) were typically formulated as
\begin{align*}
Y_t = \xi + \int^{T}_{t}f(s, Y_s, Z_s)\dif s - \int^{T}_{t}Z_s\dif B_s,
\end{align*}
where $\xi$ is  the terminal condition, $T$ the time horizon, $f$ the generator. This type of nonlinear backward stochastic differential  equations  were firstly studied by Pardoux and Peng in \cite{ES}, and they established the existence and
 uniqueness of adapted solution under the global Lipschitz condition.  Since then, many people try to weaken the conditions of generators to get the same results  and study some different forms of BSDEs. For examples,  Fan and Jiang \cite{FJ2} got the   existence and uniqueness result for a backward stochastic differential equation whose generator is Lipschitz continuous in $y$ and uniformly continuous in $z$  Lepeltier and  Mart\'{i}n \cite{LS1,LS2}  studied  BSDEs with continuous coefficients. They derived the existence of the minimal solution.  Tu and Liao \cite{LT} minimal solution of a special anticipated backward stochastic differential equation. It is now well-known that
BSDEs  provide a useful framework for formulating a lot of mathematical problems such as used in financial mathematics, optimal control, stochastic games and partial differential equations (see \cite{AnderssonAnderssonOosterlee2023,BKMM1,NO,NR} ).

In \cite{HZ}, Hao  et al.  first investigated  distribution-flow dependent SDEs.  There exists a  connection  between the this system and the  Navier-Stokes equations.  Moreover, these newly proposed
distribution-flow dependent SDEs are closely connected to quasilinear
backward Kolmogorov equations and Fokker-Planck equations.
Inspired by this literature,  we  proceed to investigate the following new equations named DFDBSDEs:
\begin{align}\label{1}
Y^{\xi}_t = \xi + \int^{T}_{t}f(s, Y^{\xi}_s, \mu^{\cdot}_{s}, Z^{\xi}_s)\dif s - \int^{T}_{t}Z^{\xi}_s\dif B_s,
 \end{align}
where $f: [0,T]\times \mR^{d}\times C_{\sP_{2}}   \times \mR^{m\times d}\rightarrow \mR^{d},$ and $\mu^{\cdot}_{s}: \forall \eta\in L^{2}_{\sF_{T}}(\Omega; \mR^{d})\rightarrow \mu^{\eta}_{t}\in \sP_{2}(\mR^{d}),$ $\mu^{\eta}_{t}$ is the distribution of $Y^{\eta}_{t}.$ By encompassing the entire distribution flow, this category of equations fundamentally differs from those discussed earlier.
 Before we continue the discussion, we give our main contributions are as follows:
\begin{itemize}
\item[$\bullet$] We investigate a new type of BSDEs,  in which the coefficients depend on distribution-flow.
\item[$\bullet$]  The existence and uniqueness results and the comparison theorems are obtained.

\item[$\bullet$] As an application of this type equations,  the minimal solution is obtained with  continuous coefficients.
\end{itemize}

We close this part by giving our organization  in this article. In Section 2, we give the necessary notations,  assumptions and the existence and uniqueness of the solution.  In Section 3, we give the comparison theorem.  In Section 4, we focus on the minimal solution.

 Finally, we make the following convention:
 the letter  $C$ with or without subscripts denotes an unimportant positive constant  which only depends on the constants in the  assumptions below and its value may vary in different cases.

\section{Notations and Assumptions}
  For $x, y \in \mR^{d},$ we use $|x |$  to denote the Euclidean norm of
$x,$  $\langle x, y\rangle$ to denote the Euclidean inner product and $\delta_{x}$  to denote the Dirac measure at point $x.$
 For $A\in \mR^{ d\times m},$     $|A |$ represents  $\sqrt{\mathrm{Tr} (AA^{\ast}).}$
Next, we will define several spaces for future use.\\

  Let $\sP(\mR^{d})$ be the space  of all probability measures, and  $\sP_{p}(\mR^{d})(p\ge1)$ denotes the subset   of $\sP(\mR^{d})$ such that for $\mu \in \sP_{p}(\mR^{d})$
 $$W_{p}(\mu):=\bigg(\bigg.\int_{\mR^{d}}|x|^{p}\mu(\dif x)\bigg)\bigg.^{\frac{1}{p}}<\infty.$$
For $ \mu, \nu\in \sP_{p}(\mR^{d})$, we define the
Wasserstein distance   as follows: $$W_{p}(\mu, \nu):=\inf_{\pi \in \Pi(\mu, \nu)}\bigg\{\bigg. \int_{\mR^{d}\times \mR^{d}}|x-y|^{p}\pi(\dif x, \dif y)   \bigg\}\bigg.^{\frac{1}{p}}, $$
where $\Pi(\mu, \nu)$ is the family of all coupling for $\mu$ and $ \nu.$ $\sP_{p}(\mR^{d})$ is a Polish space under $W_{p}$.

Given any two elements $\mu^{\cdot}, \nu^{\cdot} \in C_{\sP_2}$,
we define the distance between them as
\begin{equation}
d_{C_{\sP_2}}(\mu^{\cdot}, \nu^{\cdot})
:= \sup_{\xi \in L^{2}_{\sF_{T}}(\Omega; \mR^{d})}
\frac{W_2(\mu^\xi, \nu^\xi)}{(1+\|\xi\|^{2}_{L^{2}_{\sF_{T}}})^{\frac{1}{2}}}.
\end{equation}
Obviously,
\begin{equation}
\|\mu^{\cdot}\|_{C_{\sP_2}}
= d_{C_{\sP_2}}(\mu^{\cdot}, \delta_0).
\end{equation}

$\sC^{1}:=\bigg\{\bigg.\varphi \bigg|\bigg.\varphi: \Omega \times L^{1}_{\sF_{T}}(\Omega;\mR^{d})\rightarrow  \mR^{d}\, \mbox {is  a measurable function satisfying } $
\begin{flushright}
$\|\varphi\|_{\sC}:=\sup_{\xi\in L^{2}(\Omega; \mR^{d})}\bigg(\bigg.\frac{\mE|\varphi^{\xi}|}{1+\mE[|\xi|]}\bigg)\bigg. < \infty\bigg\}\bigg..$
\end{flushright}

$\mathcal{C}^{1}:=\bigg\{\bigg.\varphi^{\cdot} \bigg|\bigg.\varphi^{\cdot}:  L^{1}_{\sF_{T}}(\Omega;\mR^{d})\rightarrow  \mR^{d}\, \mbox {is  a measurable function satisfying } $
\begin{flushright}
$\|\varphi\|_{\mathcal{C}^{1}}:=\sup_{\xi\in L^{2}(\Omega; \mR^{d})}\bigg(\bigg.\frac{|\varphi^{\xi}|}{1+\mE[|\xi|]}\bigg)\bigg.< \infty\bigg\}\bigg..$
\end{flushright}

$\sC^{2}:=\bigg\{\bigg.\varphi \bigg|\bigg.\varphi^{\cdot}: \Omega \times L^{2}_{\sF_{T}}(\Omega;\mR^{d})\rightarrow  \mR^{d}\, \mbox {is  a measurable function satisfying } $
\begin{flushright}
$\|\varphi\|_{\sC^{2}}:=\sup_{\xi\in L^{2}(\Omega; \mR^{d})}\bigg(\bigg.\frac{\mE|\varphi^{\xi}|^{2}}{1+\mE[|\xi|^{2}]}\bigg)\bigg.^{\frac{1}{2}} < \infty\bigg\}\bigg..$
\end{flushright}

$\mathcal{C}^{2}:=\bigg\{\bigg.\varphi^{\cdot} \bigg|\bigg.\varphi^{\cdot}:  L^{2}_{\sF_{T}}(\Omega;\mR^{d})\rightarrow  \mR^{d}\, \mbox {is  a measurable function satisfying } $
\begin{flushright}
$\|\varphi\|_{\mathcal{C}^{2}}:=\sup_{\xi\in L^{2}(\Omega; \mR^{d})}\bigg(\bigg.\frac{|\varphi^{\xi}|^{2}}{1+\mE[|\xi|^{2}]}\bigg)\bigg.^{\frac{1}{2}} < \infty\bigg\}\bigg..$
\end{flushright}

$\mathcal{H}^{2}(0,T; C_{\sP_{2}}):=\bigg\{\bigg.\mu \bigg|\bigg. \mu: [0,T]\rightarrow C_{\sP_{2}} \,\mbox{is a function satisfying}\, $
\begin{flushright}
$\|f\|:=\bigg(\bigg. \int^{T}_{0}\|f(t)\|_{_{C_{\sP_{2}}}}^{2}\dif t \bigg)\bigg.^{\frac{1}{2}}<\infty\bigg\}\bigg..$
\end{flushright}

$\mathcal{M}^{2}_{\sF}(0,T; \mR^{d}):=\bigg\{\bigg. f \bigg|\bigg. f: [0,T]\rightarrow \sC \,\mbox{is an adapted sqaure-integrable function satisfying}\, $
\begin{flushright}
$\|f\|_{\mathcal{M}^{2}}:=\bigg(\bigg. \int^{T}_{0}\|f(t)\|_{_{\sC}}^{2}\dif t \bigg)\bigg.^{\frac{1}{2}}<\infty\bigg\}\bigg..$
\end{flushright}

$\mathcal{W}^{2}_{\sF}(0,T; \mR^{d}):=\bigg\{\bigg.  f\bigg|\bigg. [0,T]\rightarrow \sC \,\mbox{is an adapted sqaure-integrable function satisfying}\, $
\begin{flushright}
$\|f\|_{\mathcal{M}^{2}}:=\bigg(\bigg. \sup_{0\leq t\leq T}\|f(t)\|_{_{\sC}}^{2} \bigg)\bigg.^{\frac{1}{2}}<\infty\bigg\}\bigg..$
\end{flushright}

$L^{2}_{\sF}(0,T; \mR^{d}):=\bigg\{\bigg. f\bigg|\bigg. f \,\mbox{is adapted square-integrable stocahstic process  i.e.}\,$
\begin{flushright}
$\|f\|_{L^{2}}:=\bigg(\bigg. \mE\int^{T}_{0}|f(s)|^{2}\dif s \bigg)\bigg.^{\frac{1}{2}}<  \infty \bigg\}\bigg..$
\end{flushright}

$S^{2}_{\sF}(0,T; \mR^{d}):=\bigg\{\bigg.  f\bigg|\bigg.f \,\mbox{is adapted square-integrable stocahstic process i.e.}\,$
\begin{flushright}
$\|f\|_{S^{2}}:=\bigg(\bigg. \mE\sup_{0\leq t\leq T}|f(t)|^{2} \bigg)\bigg.^{\frac{1}{2}}<\infty\bigg\}\bigg..$
\end{flushright}

$L^{2}(0,T; \mR^{d}):=\bigg\{\bigg. f\bigg|\bigg. f \,\mbox{is adapted square integrable function  i.e.}\,
\bigg(\bigg. \int^{T}_{0}|f(s)|^{2}\dif s \bigg)\bigg.^{\frac{1}{2}}<  \infty \bigg\}\bigg..$

 For a random variable $\zeta,$ $\sL(\zeta)$ denotes the distribution of $\zeta.$

Before giving our main results, we need the following assumptions.
\begin{itemize}
\item[(H1)]  There exists some    positive constant $K$ such that  all $y_{1}, y_{2}\in \mR^{d}, z_{1}, z_{2}\in \mR^{m\times d},     \mu^{\cdot}_{1},\mu^{\cdot}_{2}$ $\in  C_{\sP_2}, $
$$|f(t,y_{1},\mu^{\cdot}_{1},z_{1} )-f(t,y_{2},\mu^{\cdot}_{2},z_{2} )| \leq K(|y_{1}-y_{2}|+|z_{1}-z_{2}|+d_{C_{\sP_2}}(\mu^{\cdot}_{1},\mu^{\cdot}_{2})).$$
\item[(H2)]$f: \Omega\times[0,T]\times \mR^{d}\times  C_{\sP_2}  \times \mR^{m\times d}\rightarrow \mR^{d}$ is a measurable function satisfying:
 $$\mE\left[\int^{T}_{0}|f(s,0,\delta_{0},0)|^{2}\dif s \right]< \infty.$$

\end{itemize}
The following lemma is  a direct result from Lemma 4.1   in \cite{WWR}  and plays a basic role in this paper.
\bl\label{50}
Let $\xi \in  L^{2}_{\sF_{T}}(\Omega; \mR^{d}), Y^{\xi}_{t} \in L^{2}_{\sF}(0,T; \mR^{d}), f(t)\in L^{2}_{\sF}(0,T; \mR^{d})$ and
$g(t)$\\ $\in L^{2}_{\sF}(0,T; \mR^{d\times m}).$ Suppose that
$$
Y^{\xi}_{t}= \xi + \int^{T}_{t} f(s)\dif s + \int^{T}_{t} g(s)\dif B_s.
$$
Then for any $\beta > 0,$
\begin{align*}
e^{\beta t}|Y^{\xi}_{t}|^{2} + \mE^{\sF_{t}}\int^{T}_{t}e^{\beta s}|g(s)|^{2}\dif s
\leq e^{\beta T}|\xi|^{2} + \frac{1}{\beta}\int^{T}_{t}e^{\beta s}|f(s)|^{2}\dif s +2 \int^{T}_{t}e^{\beta s}\langle Y^{\xi}_{s}, g(s) \rangle \dif B_{s}.
\end{align*}
\el

\section{Main results}
\subsection{Existence and uniqueness of DFDBSDEs} Now, we intend to give the existence and uniqueness for Eq.\eqref{1}.
\bt\label{0n}
Assume $(\mathrm{H1})-(\mathrm{H2}).$  Eq.\eqref{1}  has a unique  solution $(Y,Z)\in  S^{2}_{\sF}(0,T;\mR^{d}) \times L^{2}_{\sF}(0,T;\mR^{d\times m}).$
\et
\begin{proof}
$\mathbf{Step 1:}$
Setting $\mu^{\cdot,0}_{t}=\sL(\xi), Y^{\xi,0}_s=\xi,$    define the approximation solution $\mu^{\xi,n}_{t}$ by
\begin{align}\label{1+1}
Y^{\xi, n}_t = \xi + \int^{T}_{t}f(s, Y^{\xi,n}_s, \mu^{\cdot, n-1}_{s}, Z^{\xi, n}_s)\dif s - \int^{T}_{t}Z^{\xi, n}_s\dif B_s,
 \end{align}
where $\mu^{\cdot, n}_{s}:\eta \in L^{2}_{\sF_{T}}(0,T; \mR^{d}) \rightarrow \sL(Y^{\eta, n}_{t}). $  We intend to prove that
 \begin{align}\label{d1}
Y^{\cdot,n}\in \mathcal{M}^{2}_{\sF}(0,T; \mR^{d}), \mu^{\cdot, n}\in \mathcal{H}^{2}_{\sF}(0,T; C_{\sP_{2}}).
\end{align}

By lemma \ref{50},   we have
 \begin{align}\label{9}
 e^{\beta t}&|Y^{\xi,n}_t|^{2} +  \int^{T}_{t}e^{\beta s}|Z^{\xi,n}_s|^{2}\dif s\no\\
 &\leq e^{\beta T}|\xi|^{2} +   \frac{1}{\beta}\int^{T}_{t}e^{\beta s}| f(s, Y^{\xi,n}_s, \mu^{\cdot, n-1}_{s}, Z^{\xi}_s)|^{2}\dif s
  -2\int^{T}_{t}e^{\beta s}\langle Y^{\xi,n}_s,  Z^{\xi}_s\rangle\dif B_s\no\\
 &\leq e^{\beta T}|\xi|^{2} +   \frac{1}{\beta}\int^{T}_{t}e^{\beta s}| f(s, Y^{\xi,n}_s, \mu^{\cdot, n-1}_{s}, Z^{\xi}_s)|^{2}\dif s
  -2\int^{T}_{t}e^{\beta s}\langle Y^{\xi,n}_s,  Z^{\xi}_s\rangle\dif B_s\no\\
  & \leq e^{\beta T}|\xi|^{2} +  \frac{2}{\beta}\int^{T}_{t}e^{\beta s}|f(s,0,\delta_{0},0)|^{2}\dif s +\frac{6K^{2}}{\beta}\int^{T}_{t}e^{\beta s}|Y^{\xi,n}_s|^{2}\dif s\no\\
  & \quad+\frac{6K^{2}}{\beta}\int^{T}_{t}e^{\beta s}|Z^{\xi,n}_s|^{2}\dif s  +\frac{6K^{2}}{\beta}\int^{T}_{t}e^{\beta s}\|\mu^{\cdot,n-1}_s\|^{2}_{C_{\sP_{2}}}\dif s-2\int^{T}_{t}e^{\beta s}\langle Y^{\xi,n}_s,  Z^{\xi}_s\rangle\dif B_s.
 \end{align}
Choosing $\beta$ big enough such that $\frac{6K^{2}}{\beta}< \frac{1}{2},$ we have
 \begin{align}\label{13}
 e^{\beta t}&|Y^{\xi,n}_t|^{2}+ \frac{1}{2} \int^{T}_{t}e^{\beta s}|Z^{\xi,n}_s|^{2}\dif s\no\\
  & \leq e^{\beta T}|\xi|^{2} +  C\int^{T}_{t}e^{\beta s}|f(s,0,\delta_{0},0)|^{2}\dif s +C\int^{T}_{t}e^{\beta s}|Y^{\xi,n}_s|^{2}\dif s\no\\
  & \quad  +C\int^{T}_{t}e^{\beta s}\|Y^{\cdot,n-1}_s\|^{2}_{\sC}\dif s-2\int^{T}_{t}e^{\beta s}\langle Y^{\xi,n}_s,  Z^{\xi}_s\rangle\dif B_s\no\\
  &\leq C(1+|\xi|^{2}) +  C\int^{T}_{t}e^{\beta s}|f(s,0,\delta_{0},0)|^{2}\dif s +C\int^{T}_{t}e^{\beta s}|Y^{\xi,n}_s|^{2}\dif s\no\\
  & \quad  +C\int^{T}_{t}e^{\beta s}\|\mu^{\cdot,n-1}_s\|^{2}_{C_{\sP_{2}}}\dif s-2\int^{T}_{t}e^{\beta s}\langle Y^{\xi,n}_s,  Z^{\xi}_s\rangle\dif B_s
 \end{align}
Taking the expectation on both sides for the above inequality,  it holds that

\begin{align}\label{12}
 e^{\beta t}&\mE|Y^{\xi,n}_t|^{2}+ \frac{1}{2}\mE \int^{T}_{t}e^{\beta s}|Z^{\xi,n}_s|^{2}\dif s\no\\
  & \leq C(1+\mE|\xi|^{2}) +C\int^{T}_{t}e^{\beta s}\mE|Y^{\xi,n}_s|^{2}\dif s
    +C\int^{T}_{t}e^{\beta s}\|\mu^{\cdot,n-1}_s\|^{2}_{C_{\sP_{2}}}\dif s,
  \end{align}
 which implies that
\begin{align}\label{6}
&\mE|Y^{\xi,n}_t|^{2}+ \frac{1}{2}\mE \int^{T}_{t}|Z^{\xi,n}_s|^{2}\dif s\no\\
  & \leq C(1+\mE|\xi|^{2}) +C\int^{T}_{t}\mE|Y^{\xi,n}_s|^{2}\dif s
    +C\int^{T}_{t}\|\mu^{\cdot,n-1}_s\|^{2}_{C_{\sP_{2}}}\dif s,
  \end{align}
Dividing both sides by $1+\mE|\xi|^{2}$  and taking the supremum over $\xi,$ we obtain
\begin{align}\label{2}
\|Y^{\cdot,n}_s\|^{2}_{\sC}
   \leq C +C\int^{T}_{t}\|Y^{\cdot,n}_s\|^{2}_{\sC}\dif s+ C\int^{T}_{t}\|Y^{\cdot,n-1}_s\|^{2}_{\sC}\dif s
    \end{align}
When \(n=0\), the conclusion holds trivially. By induction and Gronwall's inequality, the result follows.

$\mathbf{Step 2:}$  Let us first prove the following uniform estimate:

\begin{align}\label{3}
 \sup_{n\in \mN}\|Y^{\cdot, n}_{t}\|^{2}_{\sC}\leq C,  t \in [0, T].
 \end{align}

 \begin{align}\label{4}
 \sup_{n\in \mN}\mE|Y^{\xi, n}_{t}|^{2}\leq C( \mE|\xi|^{2}+ 1), t \in [0, T].
 \end{align}
 Set
 $$q^{n}_{t}\doteq \sup_{1\leq k \leq n}\|Y^{\cdot, k}_{t}\|^{2}_{\sC},$$  by \eqref{2}, we have
\begin{align*}
q^{n}_{t}
   \leq C +C\int^{T}_{t}q^{n}_{s}\dif s.
    \end{align*}
By Gronwall's inequality,  we have
$$q^{n}_{t}\leq C,$$
which implies  \eqref{3}.
Combining $\eqref{3}$ and $\eqref{6},$    we have
\begin{align*}
\mE|Y^{\xi,n}_t|^{2}+ \frac{1}{2}\mE \int^{T}_{t}|Z^{\xi,n}_s|^{2}\dif s
  \leq C(1+\mE|\xi|^{2}) +C\int^{T}_{t}\mE|Y^{\xi,n}_s|^{2}\dif s.
 \end{align*}
Gronwall's inequality leads to  $\eqref{4}.$
Set
 $$\hat{Y}^{\xi,n,k}_{t}\doteq Y^{\xi, n}_{t}-Y^{\xi,k}_{t},$$
 $$\hat{Z}^{\xi,n,k}_{t}\doteq Z^{\xi, n}_{t}-Z^{\xi,k}_{t}. $$
 We consider the following equation
 \begin{align*}
 \hat{Y}^{\xi,n,k}_{t}&=  \int^{T}_{t}[f(s,Y^{\xi,n}_{t},\mu^{\cdot,n-1}_{t} ,Z^{\xi, n}_{t} )
    - f(s,Y^{\xi,n}_{t},\mu^{\cdot,n-1}_{t} ,Z^{\xi, n}_{t} )]\dif s\\
 &\quad   - \int^{T}_{t}\hat{Z}^{\xi,n,k}_{t}\dif B_s, t\in[0, T].
 \end{align*}
Since $d_{C_{\sP_2}}(\mu_{t}^{\cdot,n}, \nu_{t}^{\cdot,k})\leq \|Y^{\cdot,n}_{t}-Y^{\cdot,k}_{t} \|_{\sC},$
using It\^{o}'s formula and similar method as used in \eqref{9}, \eqref{13},  it holds that
\begin{align*}
 e^{\beta t}\mE&|\hat{Y}^{\xi,n,k}_{t}|^{2} + \mE\int^{T}_{t}e^{\beta s}|\hat{Z}^{\xi,n,k}_{t}|^{2}\dif s\\
 & \leq\frac{1}{\beta}\mE\int^{T}_{t}e^{\beta s}|f(s,Y^{\xi,n}_{t},\mu^{\cdot,n-1}_{t} ,Z^{\xi, n}_{t} )
 - \big. f(s,Y^{\xi,k}_{t},\mu^{\cdot,k-1}_{t} ,Z^{\xi, k}_{t} )|^{2}\dif s\\
 & \leq \frac{C}{\beta}\int^{T}_{t}e^{\beta s}|\hat{Y}^{\xi,n,k}_{s}|^{2}\dif s +\frac{C}{\beta}\int^{T}_{t}e^{\beta s}\|\hat{Y}^{\cdot,n,k}_{s}\|^{2}_{\sC}\dif s  + \frac{C}{\beta}\int^{T}_{t}e^{\beta s}|\hat{Z}^{\xi,n,k}_{s}|^{2}\dif s.
 \end{align*}
Choosing $\beta$ big enough  such that $\frac{C}{\beta}< \frac{1}{2},$  it yields
\begin{align}\label{11}
 e^{\beta t}\mE&|\hat{Y}^{\xi,n,k}_{t}|^{2} + \frac{1}{2}\mE\int^{T}_{t}e^{\beta s}|\hat{Z}^{\xi,n,k}_{t}|^{2}\dif s
  \leq \frac{C}{\beta}\int^{T}_{t}e^{\beta s}|\hat{Y}^{\xi,n,k}_{s}|^{2}\dif s +\frac{C}{\beta}\int^{T}_{t}e^{\beta s}\|\hat{Y}^{\cdot,n,k}_{s}\|^{2}_{\sC}\dif s.
 \end{align}
Dividing both sides by $1+\mE|\xi|^{2}$  and taking the supremum over $\xi,$ we obtain
\begin{align}\label{15}
 &\|\hat{Y}^{\xi,n,k}_{t}\|^{2}_{\sC}
  \leq \frac{C}{\beta}\int^{T}_{t}\|\hat{Y}^{\cdot,n,k}_{s}\|^{2}_{\sC}\dif s +\frac{C}{\beta}\int^{T}_{t}\|\hat{Y}^{\cdot,n-1,k-1}_{s}\|^{2}_{\sC}\dif s.
 \end{align}
Set
 $$q(t):= \limsup_{ n, k \rightarrow \infty}\mE\|\hat{Y}^{\cdot, n, k}_t\|^{2}_{\sC}. $$
By \eqref{3} and \eqref{15}, we get
 $$q(t)\leq C\int^{T}_{t}q(s)\dif s.$$
From Gronwall's  inequality,  we have $q(s)=0, s\in [0,T].$
Set $r(t):= \limsup_{n, k \rightarrow \infty}\mE|\hat{Y}^{\xi, n, k}_{t}|^{2}. $  Combining this and \eqref{11}, we have
$$r(t)\leq C\int^{T}_{t}r(s)\dif s.$$
Gronwall's  inequality leads to $r(s)=0, s\in [0,T].$
Furthermore,  by \eqref{3} and \eqref{4}, one has
\begin{align}\label{16}
 \lim_{_{n, k \rightarrow \infty}}\mE\int^{T}_{0}|Y^{\xi, n}_{t}-Y^{\xi,k}_{t}|^{2}\dif s=0, \lim_{_{n, k \rightarrow \infty}}\int^{T}_{0}\|Y^{\cdot, n}_{t}-Y^{\cdot,k}_{t}\|^{2}_{\sC}\dif s=0.
 \end{align}
Thus,  there exists a $Y\in \mathcal{M}^{2}_{\sF}(0,T;\sC)\cap L^{2}_{\sF}(0,T;\mR^{d})$  such that
\begin{align}\label{17}
 \lim_{_{n \rightarrow \infty}}\mE\int^{T}_{0}|Y^{\xi, n}_{t}-Y^{\xi}_{t}|^{2}\dif s=0, \lim_{_{n, k \rightarrow \infty}}\int^{T}_{0}\|Y^{\cdot, n}_{t}-Y^{\cdot}_{t}\|^{2}_{\sC}\dif s=0,
 \end{align}
which  together with \eqref{11} implies

\begin{align}\label{18}
 \lim_{_{n, k \rightarrow \infty}}\mE\int^{T}_{0}|Z^{\xi, n}_{s}-Z^{\xi,k}_{s}|^{2}\dif s=0.
 \end{align}
Thus,  there exists a $Z\in L^{2}(0,T;\mR^{d\times m})$  such that
\begin{align}\label{19}
 \lim_{_{n \rightarrow \infty}}\mE\int^{T}_{0}|Z^{\xi, n}_{s}-Z^{\xi}_{s}|^{2}\dif s=0.
 \end{align}
Taking  $n\rightarrow \infty$ in \eqref{1+1}, we have
\begin{align}\label{20}
Y^{\xi}_t = \xi + \int^{T}_{t}f(s, Y^{\xi}_s, \mu^{\cdot}_{s}, Z^{\xi}_s)\dif s - \int^{T}_{t}Z^{\xi}_s\dif B_s.
\end{align}
Obviously, $Y\in S^{2}_{\sF}(0,T; \mR^{d})\cap  W^{2}_{\sF}(0,T; \sC).$

\subsection{Mean field type of DFDBSDEs} Now,  we consider the following mean field type of DFDBSDEs:
\begin{align}\label{1n}
Y^{\xi}_t = \xi + \int^{T}_{t}f(s, Y^{\xi}_s, \mE[Y^{\cdot}_{s}], Z^{\xi}_s)\dif s - \int^{T}_{t}Z^{\xi}_s\dif B_s,
 \end{align}
where $f: [0,T]\times \mR^{d}\times \mathcal{C}^{2}   \times \mR^{m\times d}\rightarrow \mR^{d}.$
\end{proof}

We need the following assumptions.
\begin{itemize}
\item[$(\mathrm{\tilde{H}}1)$]  There exists some    positive constant $K$ such that  all $y_{1}, y_{2}\in \mR^{d}, z_{1}, z_{2}\in \mR^{m\times d},     \varphi^{\cdot}_{1},\varphi^{\cdot}_{2}$ $\in  \sC^{2}, $
$$|f(t,y_{1},\varphi^{\cdot}_{1},z_{1} )-f(t,y_{2},\varphi^{\cdot}_{2},z_{2} )| \leq K(|y_{1}-y_{2}|+|z_{1}-z_{2}|+\|\varphi^{\cdot}_{1}-\varphi^{\cdot}_{2}\|_{\sC^{2}}).$$
\item[$(\mathrm{\tilde{H}}2)$]$f: \Omega\times[0,T]\times \mR^{d}\times  \sC^{2}  \times \mR^{m\times d}\rightarrow \mR^{d}$ is a measurable function satisfying:
 $$\mE\left[\int^{T}_{0}|f(s,0,0,0)|^{2}\dif s \right]< \infty.$$
\end{itemize}
Applying similar method as used in Theorem \eqref{1n}, we have
\bt
Assume $(\mathrm{\tilde{H}1})-(\mathrm{\tilde{H}2}).$  Eq.\eqref{0n}  has a unique  solution $(Y,Z)\in  S^{2}_{\sF}(0,T;\mR^{d}) \times L^{2}_{\sF}(0,T;\mR^{d\times m}).$
\et

\subsection{Comparison theorem  of DFDBSDEs}In this section,  we will give the comparison theorem for  \eqref{1}.  Firstly, we fix $d=1$ and    give some spaces.
For $ \mu, \nu\in \sP_{2}(\mR)$, we define the
Wasserstein distance   as follows: $$W_{2,+}(\mu, \nu):=\inf_{\pi \in \Pi(\mu, \nu)}\bigg\{\bigg. \int_{\mR\times \mR}|(x-y)^{+}|^{2}\pi(\dif x, \dif y)   \bigg\}\bigg.^{\frac{1}{2}}, $$
where $\Pi(\mu, \nu)$ is the family of all coupling for $\mu$ and $ \nu.$

Given any two elements $\mu^{\cdot}, \nu^{\cdot} \in C_{\sP_2}$,
we define the distance between them as
\begin{equation}
d_{C^{+}_{\sP_2}}(\mu^{\cdot}, \nu^{\cdot})
:= \sup_{\xi \in L^{2}_{\sF_{T}}(\Omega; \mR)}
\frac{W_{2,+}(\mu^\xi, \nu^\xi)}{(1+\|\xi\|^{2}_{L^{2}_{\sF_{T}}})^{\frac{1}{2}}}.
\end{equation}
For simplicity, we define
\begin{equation}
\|\mu^{\cdot}\|_{C^{+}_{\sP_2}}
:= d_{C^{+}_{\sP_2}}(\mu^{\cdot}, \delta_0).
\end{equation}

We present the following necessary assumptions.
\begin{itemize}

\item[(H3)]  There exists some    positive constant $K$ such that  all $y_{1}, y_{2}\in \mR, z_{1}, z_{2}\in \mR^{m},      \mu^{\cdot}_{1},\mu^{\cdot}_{2}$ $\in  C_{\sP_2}, $
$$|f_{1}(t,y_{1},\mu^{\cdot}_{1},z_{1} )-f_{1}(t,y_{2},\mu^{\cdot}_{2},z_{2} )| \leq K(|y_{1}-y_{2}|+|z_{1}-z_{2}|+d_{C^{+}_{\sP_2}}(\mu^{\cdot}_{1},\mu^{\cdot}_{2})).$$

$$|f_{2}(t,y_{1},\varphi_{1},z_{1} )-f_{2}(t,y_{2},\varphi_{2},z_{2} )| \leq K(|y_{1}-y_{2}|+|z_{1}-z_{2}|+d_{C^{+}_{\sP_2}}(\mu^{\cdot}_{1},\mu^{\cdot}_{2})).$$
\end{itemize}
Consider the following equations.
\begin{align}\label{21}
Y^{\xi_{1},1}_t = \xi_{1} + \int^{T}_{t}f_{1}(s, Y^{\xi_{1},1}_s, \mu^{\cdot,1}_{s}, Z^{\xi_{1},1}_s)\dif s - \int^{T}_{t}Z^{\xi_{1},1}_s\dif B_s,
 \end{align}
and
\begin{align}\label{22}
Y^{\xi_{2},2}_t = \xi_{2} + \int^{T}_{t}f_{2}(s, Y^{\xi_{2},2}_s, \mu^{\cdot,2}_{s}, Z^{\xi_{2},2}_s)\dif s - \int^{T}_{t}Z^{\xi_{2},2}_s\dif B_s,
 \end{align}
where $\mu^{\cdot,i}_{s}: \eta \in L^{2}_{\sF_{T}}(\Omega; \mR)\rightarrow \mu^{\eta,i}_{s} \in \sP_{2}(\mR),$ and $\mu^{\eta,i}_{s} $ represents the distribution of $Y^{\eta,i}_t, i=1,2.$

\br
By the definitions of $d_{C^{+}_{\sP_2}}(\cdot,\cdot), W_{2,+}(\cdot, \cdot),$  we know that
$$d_{C^{+}_{\sP_2}}(\mu^{\cdot,1}_{t},\mu^{\cdot,2}_{t})\leq \|(Y^{\cdot,1}_t-Y^{\cdot,2}_t)^{+}\|_{\sC^{2}}.$$

\er

\bt\label{30}
Assume that $f_{1}, f_{2}$  satisfy $(\mathrm{H2})-(\mathrm{H3}).$   Furthermore,  assume that  $$f_{1}(s, Y^{\xi_{2},2}_s, \mu^{\cdot,2}_{s}, Z^{\xi_{2},2}_s) \leq f_{2}(s, Y^{\xi_{2},2}_s, \mu^{\cdot,2}_{s}, Z^{\xi_{2},2}_s).  $$  Then,   we have that
$$Y^{\xi_{1}}_t \leq Y^{\xi_{2}}_t, \mbox{a.e.}$$
\et
\begin{proof}
 Set
  $$\hat{Y}_{t}=Y^{\xi_{1},1}_t-Y^{\xi_{2},2}_t,\,\,\hat{Z}_{t}=Z^{\xi_{1},1}_t-Z^{\xi_{2},2}_t. $$
Lemma \ref{50} leads to the inequality,
\begin{align*}
 e^{\beta t}\mE&|(\hat{Y}_{t})^{+}|^{2}+\beta\int^{T}_{t}e^{\beta s}|(\hat{Y}^{\xi}_{t})^{+}|^{2}\dif s + \mE\int^{T}_{t}e^{\beta s}|\hat{Z}_{t}|^{2}\dif s\no\\
 & \leq 2\mE\int^{T}_{t}e^{\beta s}1_{\hat{Y}_{s}> 0}\langle Y^{\xi_{1},1}_t-Y^{\xi_{2},2}_t, f_{1}(s, Y^{\xi,1}_s, \mu^{\cdot,1}_{s}, Z^{\xi,1}_s)
 - \big. f_{2}(s, Y^{\xi,2}_s, \mu^{\cdot,2}_{s}, Z^{\xi,2}_s)\rangle\dif s\no\\
& \leq 2\mE\int^{T}_{t}e^{\beta s}1_{\hat{Y}_{s}> 0}\langle Y^{\xi_{1},1}_t-Y^{\xi_{2},2}_t, f_{1}(s, Y^{\xi,1}_s, \mu^{\cdot,1}_{s}, Z^{\xi,1}_s)
 - \big. f_{1}(s, Y^{\xi,2}_s, \mu^{\cdot,2}_{s}, Z^{\xi,2}_s)\rangle\dif s\no\\
&+2\mE\int^{T}_{t}e^{\beta s}1_{\hat{Y}_{s}> 0}\langle Y^{\xi_{1},1}_t-Y^{\xi_{2},2}_t, f_{1}(s, Y^{\xi,2}_s, \mu^{\cdot,2}_{s}, Z^{\xi,2}_s)
 - \big. f_{2}(s, Y^{\xi,2}_s, \mu^{\cdot,2}_{s}, Z^{\xi,2}_s)\rangle\dif s\no\\
& \leq\frac{1}{\beta}\mE\int^{T}_{t}e^{\beta s}1_{\hat{Y}_{s}> 0}|f_{1}(s, Y^{\xi,1}_s, \mu^{\cdot,1}_{s}, Z^{\xi,1}_s)
 - \big. f_{1}(s, Y^{\xi,2}_s, \mu^{\cdot,2}_{s}, Z^{\xi,2}_s)|^{2}\dif s\no\\
 & +\beta\mE\int^{T}_{t}e^{\beta s}|(\hat{Y}^{\xi}_{t})^{+}|^{2}\dif s \no\\
 & \leq \frac{C}{\beta}\mE\int^{T}_{t}e^{\beta s}|(\hat{Y}^{\xi}_{t})^{+}|^{2}\dif s +\frac{C}{\beta}\int^{T}_{t}e^{\beta s}\|(\hat{Y}^{\cdot}_{t})^{+}\|^{2}_{\sC^{2}}\dif s  + \frac{C}{\beta}\int^{T}_{t}e^{\beta s}|\hat{Z}^{\xi}_{s}|^{2}\dif s\no\\
 & +\beta\mE\int^{T}_{t}e^{\beta s}|(\hat{Y}^{\xi}_{t})^{+}|^{2}\dif s.
\end{align*}
Choosing $\beta$ big enough such that $\frac{C}{\beta}< \frac{1}{2},$ we have
\begin{align}\label{55}
 \mE&|(\hat{Y}^{\xi}_{t})^{+}|^{2} + \mE\int^{T}_{t}|\hat{Z}^{\xi}_{t}|^{2}\dif s
 \leq \frac{C}{\beta}\int^{T}_{t}|(\hat{Y}^{\xi}_{t})^{+}|^{2}\dif s +\frac{C}{\beta}\int^{T}_{t}\|(\hat{Y}^{\cdot}_{t})^{+}\|^{2}_{\sC^{2}}\dif s.
\end{align}
Dividing both sides by $1+\mE|\xi|^{2}$  and taking the supremum over $\xi,$ we obtain
\begin{align}\label{56}
 e^{\beta t}&\|(\hat{Y}^{\cdot}_{t})^{+}\|^{2}_{\sC^{2}}
 \leq \frac{C}{\beta}\int^{T}_{t}e^{\beta s}\|(\hat{Y}^{\cdot}_{t})^{+}\|^{2}_{\sC^{2}}\dif s.
\end{align}
By Gronwall's inequality,  we have
$$\|(\hat{Y}^{\cdot}_{t})^{+}\|^{2}_{\sC^{2}}=0.$$
which together with $\eqref{55}$ implies
\begin{align}\label{57}
 \mE|(\hat{Y}^{\xi}_{t})^{+}|^{2}
 \leq C\int^{T}_{t}|(\hat{Y}^{\xi}_{t})^{+}|^{2}\dif s.
\end{align}
Then, Gronwall's  inequality leads to
$\mE|(\hat{Y}^{\xi}_{t})^{+}|^{2}=0. $
Then, it yields that  $Y^{\xi,1}\leq Y^{\xi,2}, a.e.$

\end{proof}

\subsection{Comparison theorem  for    mean field type of  DFDBSDEs}
Given any two elements $\varphi^{\cdot}_{1}, \varphi^{\cdot}_{2} \in \mathcal{C}^1$,
we define the distance between them as
\begin{equation}
d_{\mathcal{C}^{1}_{+}}(\varphi^{\cdot}_{1}, \varphi^{\cdot}_{2})
:= \sup_{\xi \in L^{2}_{\sF_{T}}(\Omega; \mR)}
\frac{|(\varphi^{\xi}_{1}-\varphi^{\xi}_{2})^{+}|}{(1+\|\xi\|_{L^{1}_{\sF_{T}}})}.
\end{equation}
For simplicity, we define
\begin{equation}
\|\varphi^{\cdot}\|_{\mathcal{C}_{+}^{1}}
:= d_{\mathcal{C}_{+}^{1}}(\varphi^{\cdot}, \delta_0).
\end{equation}

Moreover,
given any two elements $\varphi^{\cdot}_{1}, \varphi^{\cdot}_{2} \in \mathcal{C}^2$,
we define the distance between them as
\begin{equation}
d_{\mathcal{C}^{2}_{+}}(\varphi^{\cdot}_{1}, \varphi^{\cdot}_{2})
:= \sup_{\xi \in L^{2}_{\sF_{T}}(\Omega; \mR)}
\bigg(\bigg.\frac{|(\varphi^{\xi}_{1}-\varphi^{\xi}_{2})^{+}|^{2}}{(1+\|\xi\|^{2}_{L^{2}_{\sF_{T}}})}\bigg)\bigg.^{\frac{1}{2}}.
\end{equation}
For simplicity, we define
\begin{equation}
\|\varphi^{\cdot}\|_{\mathcal{C}_{+}^{2}}
:= d_{\mathcal{C}_{+}^{2}}(\varphi^{\cdot}, \delta_0).
\end{equation}
\br
By the definitions of $d_{\mathcal{C}^{2}_{+}}(\cdot, \cdot)$ and $d_{\mathcal{C}^{1}_{+}}(\cdot, \cdot),$   for any $\varphi^{\cdot}_{1},\varphi^{\cdot}_{2}\in \mathcal{C}^{2},$  we know that
$$d^{2}_{\mathcal{C}^{1}_{+}}(\varphi^{\cdot}_{1},\varphi^{\cdot}_{2})\leq d^{2}_{\mathcal{C}^{2}_{+}}(\varphi^{\cdot}_{1},\varphi^{\cdot}_{2}).$$
Moreover, from the above definition, obviously, we have  $\|\varphi^{\cdot}_{1}\|_{\mathcal{C}^{1}_{+}}=\|(\varphi^{\cdot}_{1})^{+}\|_{\mathcal{C}^{1}}.$
\er

We present the following necessary assumptions.
\begin{itemize}

\item[$(\mathrm{\tilde{H}}3)$]  There exists some    positive constant $K$ such that  all $y_{1}, y_{2}\in \mR, z_{1}, z_{2}\in \mR^{m},      \varphi^{\cdot}_{1},\varphi^{\cdot}_{2}$ $\in  \mathcal{C}^{2}, $
$$|f_{1}(t,y_{1},\varphi^{\cdot}_{1},z_{1} )-f_{1}(t,y_{2},\varphi^{\cdot}_{2},z_{2} )| \leq K(|y_{1}-y_{2}|+|z_{1}-z_{2}|+d_{\mathcal{C}^{2}_{+}}(\varphi^{\cdot}_{1},\varphi^{\cdot}_{2})).$$

$$|f_{2}(t,y_{1},\varphi^{\cdot}_{1},z_{1} )-f_{2}(t,y_{2},\varphi^{\cdot}_{2},z_{2} )| \leq K(|y_{1}-y_{2}|+|z_{1}-z_{2}|+d_{\mathcal{C}^{2}_{+}}(\varphi^{\cdot}_{1},\varphi^{\cdot}_{2})).$$
\end{itemize}
Consider the following equations.
\begin{align}\label{21}
Y^{\xi_{1},1}_t = \xi_{1} + \int^{T}_{t}f_{1}(s, Y^{\xi_{1},1}_s,\mE[Y^{\cdot,1}_s], Z^{\xi_{1},1}_s)\dif s - \int^{T}_{t}Z^{\xi_{1},1}_s\dif B_s,
 \end{align}
and
\begin{align}\label{22}
Y^{\xi_{2},2}_t = \xi_{2} + \int^{T}_{t}f_{2}(s, Y^{\xi_{2},2}_s, \mE[Y^{\cdot,2}_s], Z^{\xi_{2},2}_s)\dif s - \int^{T}_{t}Z^{\xi_{2},2}_s\dif B_s,
 \end{align}

Using similar method as used in Theorem \ref{30}, we derive
\bt\label{30n}
Assume that $f_{1}, f_{2}$  satisfy $(\mathrm{\tilde{H}2})-(\mathrm{\tilde{H}4}).$  Furthermore,  assume that  $$f_{1}(s, Y^{\xi_{2},2}_s,  \mE[Y^{\cdot,2}_s] , Z^{\xi_{2},2}_s) \leq f_{2}(s, Y^{\xi_{2},2}_s,  \mE[Y^{\cdot,2}_s], Z^{\xi_{2},2}_s).  $$   We have that
$$Y^{\xi_{1}}_t \leq Y^{\xi_{2}}_t, \mbox{a.e.}$$
\et

\subsection{Minimal solution}In this section,   we intend to give an application for the comparison theorem and set $d=1.$

\bd
For any $\varphi^{\cdot}, \phi^{\cdot}\in \mathcal{C}^{1},$  we say $\varphi^{\cdot}\leq \phi^{\cdot}$ if for any  $\xi,$   we have $\varphi^{\xi} \leq \phi^{\xi}.$
\ed

For $\varphi^{\cdot}\in \mathcal{C}^{1},$  denote $\tilde{\varphi}:=\sup_{\xi \in L^{2}_{\sF_{T}}(\Omega;\mR)}\frac{\varphi^{\xi}}{1+\mE[|\xi|]}.$
Set $f(t,y,\varphi^{\cdot}_, z):=h(t,y,\tilde{\varphi}, z)$   where  $h(t,y,r, z):  [0,T]\times \mR\times \mR \times \mR^{m}\rightarrow \mR$ is a measurable function satisfying $\mE\int^{T}_{0}|h(s,0,0,0)|\dif s< \infty.$

Consider the following equation.
\begin{align}\label{28v}
Y^{\xi}_t = \xi + \int^{T}_{t}f(s, Y^{\xi}_{s},\mE[Y^{\cdot}_{s}],  Z^{\xi }_s)\dif s - \int^{T}_{t}  Z^{\xi}_{t}\dif B_{s},  t\in [0, T].
\end{align}
In the following,  we will prove the existence of minimal solution for Eq.\eqref{28v}.

We need the following assumptions:
\begin{itemize}

\item[(A1)] For all $t\in [0, T], y\in \mR,  z\in \mR^{m}, r\in \mR,$ we have
    \begin{align*}
    |h(t,y,r, z)|
    \leq K( 1+ |y| +r^{-} + |z|).
    \end{align*}

\item[(A2)] For all $t\in [0, T],y\in \mR, z\in \mR^{m},$ $h(t,y,\cdot, z)$ is increasing, i.e., $h((t,y,r_1, z)\geq h(t,y,r_2, z),$ if $r_{1} \geq r_{2}.$

\item[(A3)] The generator $h$ satisfies the following continuous condition: for any $t\in [0, T],$  $y, y^{n}\in \mR,  z, z^{n}\in \mR^{m}, r, r^{n}\in \mR,$ and if  $| y^{n}-y|\rightarrow 0$, $| z^{n}-z|\rightarrow 0,$ $|r_{n}-r| \rightarrow 0,n\rightarrow\infty, $ we have
    $$|h(t,y^{n},r_{n}, z^{n})-h(t,y,r, z)|\rightarrow 0, n\rightarrow \infty.$$
\end{itemize}

We first give the following lemma.

\bl \label{47}
 Set
 $$h_n(t,y,r,z) = \inf_{(u,q)\in \mR^{m+1};a\in \mR} [h(t,u,\nu,q)+Kn|y-u|+Kn|z-q|+ Kn(r-a)^{+}],$$
 then $h_n(t,y,r,z)$ has the following properties:
\begin{itemize}
\item[(i)] Linear growth:
$$|h_n(t,y,r, z) |
    \leq K(1+ |y| + |z| + r^{-}).$$

\item[(ii)] Monotone property  in $n:$ for any $m< n, t\in [0, T],  y\in \mR, z\in \mR^{m}, r\in \mR, $ we have
    $$h_n(t,y,r,z) \geq  h_m(t,y,r,z).$$

\item[(iii)]  Lipschitz condition: for any $n> K,   y_{1}, y_{1} \in \mR, z_{1}, z_{2} \in \mR^{m}, r_{1},r_{2} \in \mR, $ we have
$$ |h_{n}(t,y_{1}, \varphi_{1}^{\cdot},z_{1}) - h_{n}(t,y_{2}, \varphi_{2}^{\cdot},z_{2})| \leq Kn(|y_{1}-y_{2}|+|z_{1}-z_{2}|+ |r_{1}-r_{2}|).  $$

\item[(iv)] For each $n>0,$  and for any $t\in [0, T],y\in \mR, z\in \mR^{m},$ $h_{n}(t,y,\cdot,z)$ is increasing, that is, $h_{n}(t,y,r_{1},z)\geq h_{n}(t,y,r_{2},z),$ if $r_{1} \geq r_{2}.$

\item[(v)] Strong convergence: if $(y^{n}, z^{n} )\rightarrow (y, z ), n\rightarrow \infty$, and $r_{n}\rightarrow r, n\rightarrow \infty, $ we have
    $$h_{n}(t,y^{n}, r_{n}, z^{n})\rightarrow h(t,y, r, z), n\rightarrow \infty.$$
\end{itemize}
\el

\begin{proof}We  use the similar method as used in \cite{FJ2,LS1,LS2} to prove $(i),(ii),(iii)$ and $(iv)$ is obvious.  We only need to prove $(v).$ By the definition of  infimum, for each $n>0$, there exist $u^n\in \mR, q^n\in \mR^{m}, a_{n}\in \mR$   such that
\begin{align}\label{27}
& h(t,y^n,r_{n},z^n )\geq h_n(t,y^n,r_{n},z^n)\\
& \geq h(t,u^n,a_{n},q^n )+Kn|y^n-u^n|+Kn|z^n-q^n| +Kn(r_{n}-a_{n})^{+} -\frac{1}{n}\no\\
& \geq-K[1+|u^n|+|q^n|+a_{n}^{-} ]+Kn|u^n-y^n|+Kn|q^n-z^n|\no\\
& \quad +Kn(r_{n}-a_{n})^{+} -\frac{1}{n}\no\\
& \geq-K[1+|y^n|+|z^n|+r_{n}^{-} ]+K(n-1)|u^n-y^n|+K(n-1)|q^n-z^n|\no\\
& \quad +K(n-1)(r_{n}-a_{n})^{+}-\frac{1}{n}.
\end{align}
Thus, we have
\begin{align*}
&K(n-1)|y^n-u^n|+K(n-1)|z^n-q^n| +K(n-1)(r_{n}-a_{n})^{+} -\frac{1}{n}\\
& \leq 2C(1+|y^n|+|z^n| + r_{n}^{+} ).
\end{align*}
So
$$\limsup_{n\rightarrow \infty}K(n-1)|y^n-u^n|<\infty, \limsup_{n\rightarrow \infty}K(n-1)|z^n-q^n|<\infty, $$
$$\limsup_{n\rightarrow \infty}K(n-1)(r_{n}-a_{n})^{+}<\infty,  $$
which implies
$$\lim_{n\rightarrow \infty}u^{n}=y,  \lim_{n\rightarrow \infty}q^{n}=z. $$
Set $A\doteq \limsup_{n\rightarrow \infty}K(n-1)\|(r_{n}-a_{n})^{+}\|. $ There exists a $N> 0$ such that for any $n> N,$  we have

$$(r_{n}-a_{n})^{+}\leq \frac{A+1}{K(n-1)},$$
which implies
$$ a_{n} \geq r_{n} - \frac{A+1}{C(n-1)}. $$
From the assumption $(\mathrm{A}2),$ we have
\begin{align*}
h(t, y^{n},r_{n},z^{n})&\geq h_{n}(t, y^{n},r_{n},z^{n})\geq  h(t,u^n,a_{n},q^n )-\frac{1}{n}  \\
&\geq h\bigg(\bigg. t, u^n, r_{n} - \frac{A+1}{C(n-1)}, q^n)\bigg)\bigg. - \frac{1}{n}.
\end{align*}
From the assumption $(\mathrm{A}3),$ we obtain $(v).$

\end{proof}

Consider the following equations:
\begin{align}\label{28}
Y^{\xi, n}_t = \xi + \int^{T}_{t}f_{n}(s, Y^{\xi, n}_{s},\mE[Y^{\cdot, n}_{s}],  Z^{\xi, n}_s)\dif s - \int^{T}_{t}  Z^{\xi, n}_{t}\dif B_{s},  t\in [0, T],
\end{align}

\begin{align}\label{29}
U^{\xi}_{t}= \xi+ \int^{T}_{t}l(s, U^{\xi}_{s}, \mE[U^{\cdot, \xi}_{s}], V^{\xi}_{s})\dif s - \int^{T}_{t} V^{\xi}_{s}\dif B_{s},  t\in [0, T],
 \end{align}
where $l(t,y,z, \varphi^{\cdot})= K(1+ |y|+|z|+ (\tilde{\varphi})^{-})$, by the comparison theorem in Theorem \ref{30}, for any $t\in [0, T]$, $n\geq m, m,n\in N, U_{t}^{\xi}\geq Y^{\xi, n}_t \geq Y^{\xi, m}_t, a.e.$

Before  giving our main result, we give the following lemma.
\bl\label{45}
 There exists a constant $C>0$  such that
$$ \sup_{n}\mE\|Y^{\cdot,n}_t\|^{2}_{\sC}  \leq C.$$

$$\sup_{n}\mE\int^{T}_{0}\|Y^{\cdot,n}_s\|^{2}_{\sC}\dif s < C.  $$

 $$
\sup_{n}\mE|Y^{\xi,n}_t|^{2}  \leq C(1+\mE|\xi|^{2}).
$$

$$
\sup_{n}\mE\int^{T}_{0}|Y^{\xi,n}_s|^{2}\dif s < C(1+\mE|\xi|^{2}).
$$
$$
\sup_{n}\mE\int^{T}_{0}|Z^{\xi,n}_s|^{2}\dif s < C(1+\mE|\xi|^{2}).
$$
\el
\begin{proof}
Using  It\^{o}'s formula to $|Y^{\xi,n}_t|^{2}$, we have
\begin{align}\label{31}
 \mE|\xi|^{2} &= \mE|Y^{\xi,n}_t|^{2} - 2\mE\int^{T}_{t}Y^{\xi,n}_s f_{n}(s, Y^{\xi, n}_{s},\mE[Y^{\cdot, n}_{s}],  Z^{\xi, n}_s )\dif s
    + \mE\int^{T}_{t}|Z^{\xi,n}_s|^{2}\dif s.
\end{align}
 Setting $\varphi_{n}^{\cdot}(t):=\mE[Y^{\cdot,n}_t],$   we know that $|\tilde{\varphi}_{n}(t)|^{2}\leq \|\varphi_{n}^{\cdot}(t)\|^{2}_{\sC^{2}}.$
  Thus, by $(\mathrm{A}1)-(\mathrm{A}2)$  and  Lemma \ref{47}, we have
\begin{align}
 \mE|Y^{\xi,n}_t|^{2} + &\mE\int^{T}_{t}|Z^{\xi,n}_s|^{2}\dif s = \mE|\xi|^{2} + \mE\int^{T}Y^{\xi,n}_s f_{n}(s, Y^{\xi, n}_{s},\mE[Y^{\cdot, n}_{s}],  Z^{\xi, n}_s )\dif s
\no \\
 & \leq C+C\mE|\xi|^{2} + C\mE\int^{T}_{t}|Y^{\xi,n}_s|^{2}\dif s  + \frac{C}{\beta}\mE\int^{T}_{t}|Z^{\xi,n}_s|^{2}\dif s +C\mE\int^{T}_{t}\|Y^{\xi,n}_s\|^{2}_{\sC^{2}}\dif s  \no \\
 & \leq C(1+\mE|\xi|^{2}) + C\mE\int^{T}_{t}|Y^{\xi,n}_s|^{2}\dif s  + \frac{C}{\beta}\mE\int^{T}_{t}|Z^{\xi,n}_s|^{2}\dif s +C\mE\int^{T}_{t}\|Y^{\xi,n}_s\|^{2}_{\sC^{2}}\dif s.
\end{align}
So, choose a fixed $\beta>0$ such that $ \frac{C}{\beta}=\frac{1}{2},$ we have
\begin{align}\label{32}
 \mE|Y^{\xi,n}_t|^{2} + \frac{1}{2}\mE\int^{T}_{t}|Z^{\xi,n}_s|^{2}\dif s \leq C(1+\mE|\xi|^{2})+ C\mE\int^{T}_{t}|Y^{\xi,n}_s|^{2}\dif s+C\mE\int^{T}_{t}\|Y^{\xi,n}_s\|^{2}_{\sC^{2}}\dif s.
\end{align}
Dividing both sides by $1+\mE|\xi|^{2}$  and taking the supremum over $\xi,$ we obtain
\begin{align}\label{33}
 \mE\|Y^{\xi,n}_t\|^{2}_{\sC^{2}}  \leq C+ C\mE\int^{T}_{t}\|Y^{\xi,n}_s\|^{2}_{\sC^{2}}\dif s.
\end{align}
By Gronwall's Lemma, we obtain
\begin{align}\label{34}
\mE\|Y^{\xi,n}_t\|^{2}_{\sC^{2}}  \leq C.
\end{align}
Thus
\begin{align}\label{35}
\sup_{n}\mE\int^{T}_{0}\|Y^{\xi,n}_t\|^{2}_{\sC^{2}}\dif s < C.
\end{align}
Combining \eqref{32},  \eqref{34} and  \eqref{35},   we  have
\begin{align}\label{36}
\sup_{n}\mE|Y^{\xi,n}_t|^{2}  \leq C(1+\mE|\xi|^{2}),
\end{align}
which implies
\begin{align}\label{37}
\sup_{n}\mE\int^{T}_{0}|Y^{\xi,n}_s|^{2}\dif s < C(1+\mE|\xi|^{2}).
\end{align}
Again, by \eqref{32},  one has
\begin{align}\label{38}
\sup_{n}\mE\int^{T}_{0}|Z^{\xi,n}_s|^{2}\dif s < C(1+\mE|\xi|^{2}).
\end{align}
The proof is complete.
\end{proof}

\bt[minimal-solution theorem]
Under the assumptions $(\mathrm{A1})-(\mathrm{A5}), $ Eq. \eqref{28v} has a minimal solution, that is if $\bar{Y}^{\xi}$ is another solution of Eq.\eqref{28v}, we have
 $$Y^{\xi}_t\leq \bar{Y}^{\xi}_t, a.e.$$
\et

\begin{proof}
Due to for any $t\in [0, T]$, $n\geq m,m,n\in N, U^{\xi}_{t}\geq Y^{\xi, n}_{t} \geq Y^{\xi, m}_{t}, $ a.e.,   there exists a stochastic process $\{Y^{\xi}_{t},t\in [0,T]\}$ such that $Y^{\xi, n}_{t} \uparrow Y^{\xi}_{t},n\rightarrow \infty.$
Due to  Monotone convergence theorem,  $\mE\int^{T}_{0}|Y^{\xi, n}_{t}-Y^{\xi, m}_{t}|^{2}\dif t\rightarrow 0, n\rightarrow \infty.$
Using It\^{o}'s formula to $|Y^{\xi, n}_{t}-Y^{\xi, m}_{t}|^{2}$, we obtain
\begin{align}\label{40}
\mE&|Y^{\xi, n}_{t}-Y^{\xi, m}_{t}|^2 + \mE\int^{T}_{t}|Z^{\xi, n}_{t}-Z^{\xi, m}_{t}|^{2}\dif s\no\\
 &\leq 2\mE\int^{T}_{t}(Y^{\xi, n}_{s}-Y^{\xi, m}_{s})(f_{n}(s, Y^{\xi, n}_{s},Y^{\cdot, n}_{s},  Z^{\xi, n}_s )-f_{m}(s, Y^{\xi, m}_{s},Y^{\cdot, m}_{s},  Z^{\xi, m}_s ))\dif s.
\end{align}
By  Lemma 2.1, Lemma 2.2, we have
\begin{align*}
&\mE\int^{T}_{t}|Z^{\xi, n}_{s}-Z^{\xi, m}_{s}|^{2}\dif s\no\\
 & \leq 2\bigg(\bigg. \mE\int^{T}_{t}|Y^{\xi, n}_{s}-Y^{\xi, m}_{s}|^{2}\dif s \bigg)\bigg.^{\frac{1}{2}}\bigg(\bigg. \mE\int^{T}_{t}|f_{n}(s, Y^{\xi, n}_{s},\mE[Y^{\cdot, n}_{s}],  Z^{\xi, n}_s )\no\\
 &\quad\quad\quad\quad\quad\quad\quad\quad\quad\quad\quad\quad\quad\quad\quad-f_{m}(s, Y^{\xi, m}_{s},\mE[Y^{\cdot, m}_{s}],  Z^{\xi, m}_s )|^{2} \dif s  \bigg)\bigg.^{\frac{1}{2}}\no\\
 & \leq C(1+\mE|\xi|^{2})^{\frac{1}{2}}\bigg(\bigg. \mE\int^{T}_{t}|Y^{\xi, n}_{s}-Y^{\xi, m}_{s}|^{2}\dif s \bigg)\bigg.^{\frac{1}{2}}.
 \end{align*}
Thus
$$\mE\int^{T}_{0}|Z^{\xi, n}_{s}-Z^{\xi, m}_{s}|^{2}\dif s\rightarrow 0, n,m\rightarrow \infty. $$
So, there exists a $Z\in L^{2}_{\sF}(0, T; \mR^{d})$ such that $\lim_{n\rightarrow \infty}\mE\int^{T}_{0}|Z^{\xi, n}_s-Z^{\xi, n}_s|^{2}\dif s=0.$
Again, from \eqref{40},  we have
\begin{align*}
&\mE|Y^{\xi, n}_{t}-Y^{\xi, m}_{t}|^2 \\
 &\leq C\mE\int^{T}_{0}|Z^{\xi, n}_{s}-Z^{\xi, m}_{s}|^{2}\dif s+C\mE\int^{T}_{0}|Y^{\xi, n}_{s}-Y^{\xi, m}_{s}|^{2}\dif s +C\mE\int^{T}_{0}\|Y^{\cdot, n}_{s}-Y^{\cdot, m}_{s}\|_{\sC}^{2}\dif s.
 \end{align*}
Then, we have
\begin{align*}
&\limsup_{n,m\rightarrow \infty}\mE|Y^{\xi, n}_{t}-Y^{\xi, m}_{t}|^2 \\
 &\leq +C\mE\int^{T}_{0}\limsup_{n,m\rightarrow \infty}\|Y^{\cdot, n}_{s}-Y^{\cdot, m}_{s}\|_{\sC}^{2}\dif s.
 \end{align*}
Thus, dividing both sides by $1+\mE|\xi|^{2}$ for the above inequality  and taking the supremum over $\xi,$  we have
\begin{align*}
&\limsup_{n,m\rightarrow \infty}\mE\|Y^{\cdot, n}_{t}-Y^{\cdot, m}_{t}\|^2_{\sC}  \leq C \mE\int^{T}_{t}\limsup_{n,m\rightarrow \infty}\|Y^{\cdot, n}_{s}-Y^{\cdot, m}_{s}\|_{\sC} ^{2}\dif s \bigg)\bigg.,
 \end{align*}
which implies
\begin{align*}
\lim_{n, m\rightarrow \infty}\mE\|Y^{\cdot, n}_{t}-Y^{\cdot, m}_{t}\|^2_{\sC}=0.
\end{align*}
From the above equality  and  dominated convergence theorem,  we have
$$\lim_{n\rightarrow \infty, m\rightarrow \infty}\mE\int^{T}_{0}\|Y^{\cdot, n}_{s}-Y^{\cdot, m}_{s}\|^{2}_{\sC}\dif s =0.$$
Thus
$$\lim_{n\rightarrow \infty, m\rightarrow \infty}\mE\int^{T}_{0}\|Y^{\cdot, n}_{s}-Y^{\cdot}_{s}\|^{2}_{\sC}\dif s =0.$$
Using It\^{o}'s formula and Lemma \ref{47}, Lemma \ref{45}, we can easily obtain
$$\lim_{n\rightarrow \infty}\mE\sup_{t\in [0, T]}|Y^{\xi, n}_{t}-Y^{\xi}_{t}|^{2}\dif t =0.$$
 $$\lim_{n\rightarrow \infty}\mE\sup_{t\in [0, T]}\|Y^{\cdot, n}_{s}-Y^{\cdot}_{s}\|^{2}_{\sC}\dif t =0.$$
 Furthermore, there exists a subsequence of $\{n\}$, which we  still denote this subsequence by $\{n\}$ such that
$$\mE\int^{T}_{0} |Y^{\xi, n}_{t}-Y^{\xi}_{t}|\dif t \leq \frac{1}{2^n},\mE\int^{T}_{0} \|Y^{\cdot, n}_{s}-Y^{\cdot}_{s}\|_{\sC}\dif t \leq \frac{1}{2^n} , \mE\int^{T}_{0}|Z^{\xi, n}_{t}-Z^{\xi}_{t}| \dif t \leq \frac{1}{2^n}.$$

\begin{align*}
& |f_n(s, Y^{\xi, n}_{s},Y^{\cdot, n}_{s},  Z^{\xi, n}_s )|\leq K(1+|Y^{\xi, n}_{s}|+|Z^{\xi, n}_s |+\|Y^{\cdot, n}_{s}\|_{\sC})\\
& \leq C(1+ \sup_n |Y^{\xi, n}_{s} |+\sup_n |Z^{\xi, n}_s |+\sup_n \|Y^{\cdot, n}_{s}\|_{\sC}),
\end{align*}

\begin{align*}
 \mE\int^{T}_{0}\sup_n \mE|Y^{\xi, n}_{s} | \dif s &\leq C\mE\int^{T}_{0} \sup_n\mE|Y^{\xi, n}_{s}- Y^{\xi}_{s}| \dif s
 + C\mE\int^{T}_{0} |Y^{\xi}_{s} | \dif s\\
&   \leq C\mE\int^{T}_{0}\sum_{n=1} ^{\infty} |Y^{\xi, n}_{s}  - Y^{\xi}_{s}| \dif s + C\mE\int^{T}_{0} |Y^{\xi}_{s}| \dif s < \infty.
\end{align*}
Thus $$\sup_n |Y^{\xi, n}_{t}|\in L^1_{\sF} (0,T;\mR). $$
Using the similar method, we  get:
$$\sup_n \|Y^{\xi, n}_{t}\|_{\sC}\in L^1(0,T;\mR),$$
$$\sup_n |Z^{\xi, n}_{t}|\in L^1_{\sF} (0,T;\mR^{d}).$$
  Dominated convergence theorem leads to
$$\int^{T}_{0}f_n(s, Y^{\xi, n}_{s},Y^{\cdot, n}_{s},  Z^{\xi, n}_s )\dif s \rightarrow \int^{T}_{0} f(s, Y^{\xi}_{s},Y^{\cdot}_{s},  Z^{\xi}_s )\dif s, n\rightarrow \infty.$$
By BDG's inequality, we have
$$\mE\sup_{t\in [0,T]}\bigg|\bigg.\int^{T}_{t}  Z^{\xi, n}_s \dif B_s - \int^{T}_{t}  Z^{\xi}_s \dif B_s\bigg|\bigg.^2 \leq C \mE \int^{T}_{t}|Z^{\xi, n}_s-Z^{\xi}_s|^2\dif s \rightarrow 0, n\rightarrow \infty.$$
Thus there exists a subsequence, which we still denote by $\{n\}$ such that
$$\sup_{t\in [0,T]}\left|Z^{\xi, n}_s \dif B_s - \int^{T}_{t}  Z^{\xi}_s \dif B_s\right|\rightarrow 0, n\rightarrow \infty.$$
Then $(Y^{\xi},Z^{\xi})$ is a solution of equation \eqref{1}. Now, we are going to prove $Y^{\xi}$ is a minimal solution of equation \eqref{1}. Assume that $(\bar{Y}^{\xi},\bar{Z}^{\xi})$ is another solution of Eq.\eqref{28v},  by the comparison theorem,  we  know  that $Y^{\xi, n}\leq \bar{Y}^{\xi}.$  Since $\lim_{n\rightarrow \infty }Y^{\xi, n}=Y^{\xi}, a.e., $   we  have $Y^{\xi}\leq \bar{Y}^{\xi}, a.e.$  for any $t\in[0,T].$  The proof is complete.
\end{proof}

$\mathbf{Future\, Directions:}$ Regarding such equations \eqref{1}, in subsequent research, we intend to investigate their applications in control, large deviations, and averaging principles, among other areas of study.

\section*{Funding}
This research was supported by the National Natural Science Foundation of China (Grant no. 11626236), the Fundamental Research Funds for the Central Universities of South-Central Minzu University (Grant no. CZY15017).

\end{document}